\documentclass[11pt,a4paper]{amsart}
\usepackage[T1]{fontenc}
\usepackage{lmodern}
\usepackage[margin=26mm,top=24mm,bottom=24mm]{geometry}
\usepackage{amssymb,booktabs}
\usepackage[unicode,hidelinks]{hyperref}
\hypersetup{
  pdftitle={The limiting density of (10,8)-free triple systems},
  pdfauthor={Qiankun Liu and Chunxiang Wang},
  pdfsubject={A finite pair inequality and the eight-edge Brown-Erdos-Sos problem},
  pdfkeywords={Extremal hypergraphs, Brown--Erd\H{o}s--S\'os problem,
               generalized Ramsey numbers, two-shadow},
  pdflang={en}}

\newtheorem{theorem}{Theorem}
\newtheorem{claim}{Claim}
\newtheorem{corollary}{Corollary}

\newenvironment{claimproof}
  {%
   \begin{proof}[Proof of Claim~\theclaim]}
  {\end{proof}}
\newcommand{\pairs}[1]{\binom{#1}{2}}
\newcommand{\ind}{\mathbf{1}}
\newcommand{\BES}{Brown--Erd\H{o}s--S\'os}

\makeatletter
\let\amssection\section
\renewcommand{\section}{\@ifstar{\amssection*}{%
  \@startsection{section}{1}{\z@}
    {.7\linespacing\@plus\linespacing}{.5\linespacing}
    {\normalfont\bfseries\raggedright\let\@secnumfont\bfseries}}}

\let\amsadminfootnotes\@adminfootnotes
\renewcommand{\@adminfootnotes}{%
  \begingroup
    \let\@keywords\@empty
    \let\@subjclass\@empty
    \amsadminfootnotes
  \endgroup}
\@ifundefined{subjclassname@2020}
  {\@namedef{subjclassname@2020}{2020 Mathematics Subject Classification}}{}

\renewcommand{\@setauthors}{%
  \begingroup
    \centering\normalfont\normalsize
    \renewcommand{\thefootnote}{\fnsymbol{footnote}}%
    \let\thanks\footnote
    \renewcommand{\email}[1]{\href{mailto:##1}{\nolinkurl{##1}}}%
    \authors\par
  \endgroup}
\renewenvironment{abstract}{%
  \global\setbox\abstractbox=\vtop\bgroup
    \normalfont\small\setlength{\parindent}{0pt}%
    {\centering\bfseries\abstractname\par}%
    \smallskip
    \begingroup
      \leftskip=3pc \rightskip=3pc
      \noindent\ignorespaces
}{%
    \par\endgroup
    \medskip
    {\scriptsize
     \spaceskip=.28em plus .08em minus .04em\relax
     \@setkeywords\par
     \@setsubjclass\par}%
  \egroup}
\makeatother

\title[The limiting density of (10,8)-free triple systems]
      {The limiting density of $(10,8)$-free triple systems}
\author[Qiankun Liu]{Qiankun Liu\thanks[2]{\protect\raggedright
  Department of Mathematics, University of Mississippi,
  Oxford, MS 38677, USA. \email{qliu5@go.olemiss.edu}}}
\author[Chunxiang Wang]{Chunxiang Wang\thanks[1]{\protect\raggedright
  Corresponding author. School of Mathematics and Statistics, Hubei Key Laboratory of
  Mathematical Sciences, Central China Normal University, Wuhan, China.
  \email{wcxiang@mail.ccnu.edu.cn}.
  \href{https://orcid.org/0000-0002-5720-7681}{ORCID~0000-0002-5720-7681}.}}
\date{11 December 2026}

\begin{document}
\begin{abstract}
A triple system is a family of three-element subsets of a vertex set.
Let \(B_3(n,v,e)\) be the maximum number of triples in an \(n\)-vertex
system in which every \(e\) distinct triples span more than \(v\)
vertices. Brown, Erd\H{o}s and S\'os introduced this extremal problem
in 1973. For \((v,e)=(10,8)\), Pikhurko and Sun conjectured that
\(B_3(n,10,8)=(3/16+o(1))n^2\) as \(n\to\infty\).
We prove their conjecture by establishing an upper bound that matches
their construction. We set aside edge-disjoint configurations of four
triples on six vertices and assign weights to vertex pairs in the
remaining system. If three triples span five vertices and five other
triples span seven, the two vertex sets meet in at most one vertex,
since the eight triples must span at least eleven. This controls
double counting, and a sharp bound on the total pair weight inside
each removed configuration completes the proof. Consequently, every
edge-colouring of \(K_n\) in which each \(K_{10}\) receives at least
\(38\) colours uses at least \((13/16-o(1))n\) colours.
\end{abstract}
\maketitle

\section{Introduction}\label{sec:intro}

A \emph{triple system} is a family of distinct three-element subsets of
a vertex set. Its edges are the triples. How many triples can be placed
on \(n\) points if no eight of them fit on ten points? This is one of a
family of questions posed by Brown, Erd\H{o}s and S\'os~\cite{BES}.
We obtain the upper bound by counting the distinct vertex pairs that
the triples require.
For a triple system \(F\),
let \(V(F)\) and \(E(F)\) be its vertex and edge sets, and put
\(e(F)=|E(F)|\). Write \(\pairs{X}\) for the set of unordered pairs in
\(X\) and \(\triangle\) for symmetric difference. Abbreviate \(\{x,y\}\)
and \(\{x,y,z\}\) to \(xy\) and \(xyz\). For \(J\subseteq E(F)\), let
\(V(J)=\bigcup_{h\in J}h\), and write \(u_X(J)=|V(J)\setminus X|\)
for the number of its vertices outside \(X\). An
\emph{\((s,k)\)-configuration} is a set \(J\) of \(k\) edges with
\(|V(J)|\le s\). A triple system is \emph{\((s,k)\)-free} if it
contains no such configuration.

Let \(B_3(n,v,e)\) be the maximum number of edges in an \(n\)-vertex
\((v,e)\)-free triple system. At the vertex threshold \(v=e+2\), write
\[
   \pi_e=\lim_{n\to\infty}\frac{B_3(n,e+2,e)}{n^2}
   \qquad (e\ge2).
\]
We call \(F\) \emph{admissible} if the subsets \(J\subseteq E(F)\)
of its edge set satisfy the \emph{sparsity conditions}
\[
 \begin{aligned}
   |V(J)|&\ge |J|+2 &&\text{for }2\le |J|\le7,\\
   |V(J)|&\ge 11    &&\text{for }|J|=8.
 \end{aligned}
\]
Let \(g(n)\) be the maximum of \(e(F)\) over admissible \(n\)-vertex
triple systems.

For \(p\in\pairs{V(F)}\), a \emph{\(j\)-edge witness} for \(p\) is a set
\(J\subseteq E(F)\) of \(j\) edges such that \(|V(J)\cup p|\le j+2\).
Following the pair notation of Pikhurko and Sun~\cite[Section~2]{PS}, put
\[
 \begin{aligned}
   P_j(F)&=\{p\in\pairs{V(F)} : p\text{ has a \(j\)-edge witness in }F\},\\
   P_{\le4}(F)&=\bigcup_{j=1}^{4}P_j(F).
 \end{aligned}
\]
In particular, \(P_1(F)\) is the \emph{two-shadow} of \(F\), the set of
pairs covered by its edges. Under the sparsity conditions, a witness
\(J\) of size \(1\le j\le7\) satisfies \(p\subseteq V(J)\) and
\(|V(J)|=j+2\). Indeed, \(j+2\le |V(J)|\le |V(J)\cup p|\le j+2\),
where the first inequality follows from uniformity when \(j=1\).

For each pair outside the two-shadow we record whether it has a
two-edge witness and whether it has a three-edge witness.
Write \(\ind_C\) for the indicator of a set \(C\).
For a triple system \(H\), define the weight of \(p\in\pairs{V(H)}\) by
\[
 \begin{aligned}
   A(H)&=P_2(H)\setminus P_1(H),\qquad B(H)=P_3(H)\setminus P_1(H),\\
   w_H(p)&=6\ind_{P_1(H)}(p)+3\ind_{A(H)}(p)+\ind_{B(H)}(p).
 \end{aligned}
\]
For subhypergraphs of \(F\), all pair sets and weights are taken on
\(\pairs{V(F)}\).
The auxiliary graph on \(E(H)\) joins two triples if they share a pair.
We identify each component with its set of triples. A two-edge component
\(D=\{xuv,yuv\}\) is a \emph{diamond} with \emph{tip pair} \(xy\).
For a singleton component \(\{S\}\), let \(G_S\) consist of \(S\) and
the two triples of each diamond whose tip pair is contained in \(S\).

For the colouring application, let \(f(n,p,q)\) be the minimum
number of colours in an edge-colouring of \(K_n\) in which every \(K_p\)
receives at least \(q\) colours. Write \(q_{\mathrm{lin}}(p)=\binom p2-p+3\).
All local parameters are fixed while \(n\) tends to infinity.

The classical \BES\ conjecture predicts that \(B_3(n,e+3,e)=o(n^2)\)
for every fixed \(e\ge3\)~\cite{BES,CGLS}. At the threshold \(v=e+2\)
studied here, \(B_3(n,e+2,e)=\Theta(n^2)\) for every fixed
\(e\ge2\)~\cite{BES}. Delcourt and Postle~\cite{DP}
proved that the limiting density \(\pi_e\) exists. The values for
\(2\le e\le7\) are known (see~\cite{GKLPS} and the references there).
Chao, Huang and Liu~\cite[Theorem~1.1]{CHL} showed that \(\pi_e=1/5\)
for every odd \(e\ge3\). Thus eight was the smallest edge count for
which the density remained undetermined~\cite{BPSWZ}.

For eight edges, Pikhurko and Sun conjectured that their construction
is asymptotically optimal, with \(\pi_8=3/16\)~\cite[Conjecture~1.3]{PS}.
Bodn\'ar, Pikhurko, Sun, Wang and Zeng~\cite[Theorem~1.2]{BPSWZ}
subsequently obtained
the upper bound \(\pi_8\le5053/26544\). Theorem~\ref{thm:density}
confirms the conjecture of Pikhurko and Sun by showing that every
\(n\)-vertex \((10,8)\)-free triple system has at most
\((3/16+o(1))n^2\) edges.

The eight-edge density also enters the colouring problem at
\(q_{\mathrm{lin}}(10)=38\). At this threshold Erd\H{o}s and
Gy\'arf\'as~\cite{EG} showed that \(f(n,10,38)=\Theta(n)\).
Corollary~\ref{cor:colour} gives a lower bound on the linear coefficient.

To bound \(\pi_8\) from above, we first count vertex pairs in the
systems defining \(g(n)\). The construction of Pikhurko and
Sun~\cite{PS} suggests the coefficient in this count. Its building
block consists of the triples \(xyz,xuv,yuv\) on five distinct vertices.
They cover eight of the ten pairs on those vertices. This suggests an
average of \(8/3\) pairs per triple when covered pairs and pairs
witnessed by small configurations are counted together.

For any \(n\)-vertex triple system \(F\) satisfying the sparsity
conditions, a lower bound of \((8/3)e(F)\) on \(|P_{\le4}(F)|\)
would therefore give
\[
   e(F)\le \frac{3}{8}|P_{\le4}(F)|
        \le \frac{3}{8}\binom{n}{2}
        = \frac{3}{16}n(n-1).
\]
A \emph{\((6,4)\)-configuration} in \(F\) is a set of four distinct
triples spanning at most six vertices. Under the sparsity conditions
above, each such configuration spans exactly six vertices and witnesses
all fifteen pairs on them. Let \(q\) be the size of any
inclusion-maximal family of pairwise edge-disjoint
\((6,4)\)-configurations in \(F\). Our first theorem adds \(4q/3\) to
the lower bound \((8/3)e(F)\) on \(|P_{\le4}(F)|\).

\begin{theorem}\label{thm:finite}
Let \(F\) satisfy the sparsity conditions, and let \(Q_1,\ldots,Q_q\)
be any inclusion-maximal family of pairwise edge-disjoint
\((6,4)\)-configurations in \(F\). Then
\[
  3|P_{\le4}(F)|\ge 8e(F)+4q.
\]
\end{theorem}

The coefficient of \(e(F)\) is sharp. The admissible systems in
\cite[Lemma~3.5]{PS} are \((6,4)\)-free, so \(q=0\), and they satisfy
\(|P_{\le4}(F)|/e(F)\to8/3\).

To pass from \(g(n)\) to \(B_3(n,10,8)\), observe that admissible
systems are precisely the \((10,8)\)-free triple systems that also
exclude \((j+1,j)\)-configurations for \(2\le j\le7\).
The \hypertarget{dp-reduction}{reduction of Delcourt and Postle}%
~\cite[Theorem~2.1 of arXiv v2]{DP} at \(k=8\) equates the
normalised upper limits, and their \hypertarget{dp-limit}{limit theorem}%
~\cite[Theorem~1.2]{DP} identifies the common value with \(\pi_8\).
The \hypertarget{ps-lower}{construction of Pikhurko and Sun}%
~\cite[Theorem~1.2 and Section~3]{PS} gives the lower bound
\(\pi_8\ge3/16\). Theorem~\ref{thm:finite} gives the matching upper bound.

\begin{theorem}\label{thm:density}
The limiting density of \((10,8)\)-free triple systems is
\[
  \pi_8=\lim_{n\to\infty}\frac{B_3(n,10,8)}{n^2}=\frac{3}{16}.
\]
Equivalently, \(B_3(n,10,8)=(3/16+o(1))n^2\).
\end{theorem}

\subsection*{Methodology}\label{sec:method}
We prove the upper bound by grouping triples and assigning weights to
vertex pairs. \mbox{OpenAI Codex} (GPT-6) produced a pre-submission proof
review covering the three- and five-edge witness argument, the weight
bound of 18 on the six vertices of a removed configuration and the
passage to the limiting density. We also used Codex to redraft the
introduction and parts of the proof exposition, check the cited results
and write Python scripts. These scripts test the local examples,
enumerate all admissible systems on seven labelled vertices and check
the six-vertex bound for every four-edge complement. The general proof
is independent of these computations.

\section{Proofs of Theorems 1 and 2}\label{sec:proofs}

\begin{proof}[Proof of Theorem~\ref{thm:finite}]
Fix an inclusion-maximal family \(Q_1,\ldots,Q_q\) as in the statement,
and put \(X_i=V(Q_i)\). Each \(X_i\) has exactly six vertices by the
sparsity condition for four edges. Take \(V(H)=V(F)\) and
\(E(H)=E(F)\setminus\bigcup_{i=1}^{q}Q_i\). The triple system \(H\)
inherits the sparsity conditions. A \((6,4)\)-configuration among its
edges could be added to the chosen family, so \(H\) is \((6,4)\)-free.

We first count pairs in \(H\), then account for the pairs in each
\(X_i\). The count in \(H\) uses only admissibility and
\((6,4)\)-freeness. For brevity, write \(A=A(H)\), \(B=B(H)\) and
\(w=w_H\). A covered pair has weight six, and a pair in \(A\cap B\)
has weight four. Every positive weight is at most six and is assigned
to a pair in \(P_{\le4}(F)\). We begin by determining which components
of the auxiliary graph to count together.

\begin{claim}\label{clm:components}
Each component contains at most three triples, and distinct components
have disjoint two-shadows. If the tip pair of a diamond belongs to
\(P_1(H)\), a unique triple \(S\) covers it, and \(\{S\}\) is a singleton
component. Each pair in such an \(S\) is the tip pair of at most one diamond.
\end{claim}

\begin{claimproof}
In a component of size at least four, choose four triples in connected
order, so that each after the first shares a pair with an earlier
triple and introduces at most one vertex. This gives
four edges on at most six vertices, contrary to the choice of \(H\).
A pair in the two-shadows of two distinct components would make two
of their triples adjacent.

Suppose \(S\) covers the tip pair \(p\) of a diamond \(D\). Then \(S\)
lies in a different component. If \(S\) had a neighbour \(T\), then
\(\{S,T\}\) and \(D\) would be edge-disjoint two-edge witnesses for
\(p\), each spanning four vertices containing \(p\). Their union would
span at most
\(4+4-2=6\) vertices. Thus \(S\) is a singleton, and any other triple
covering \(p\) would be adjacent to it. Likewise, two distinct diamonds
with tip pair \(p\) would give four edges on at most six vertices.
\end{claimproof}

By Claim~\ref{clm:components}, each \(G_S\) contains at most three
diamonds, one for each pair in \(S\). Each diamond with a covered tip
pair belongs to exactly one \(G_S\), so these groups are pairwise
edge-disjoint. The remaining edges belong to three-edge components or
to diamonds whose tip pairs lie outside \(P_1(H)\).

To compare the pairs contributed by different groups, we use the
\hypertarget{common-pair-sumset}{sumset observation} of Glock, Kim,
Lichev, Pikhurko and Sun~\cite[Lemma~5.1]{GKLPS}. In a
\((10,8)\)-free triple system, if \(J_1,\ldots,J_s\) are pairwise
edge-disjoint witnesses for a common pair \(p\), then
\(\sum_{i=1}^s |J_i|\ne8\). Indeed, each \(V(J_i)\cup p\) contains
both vertices of \(p\) and at most \(|J_i|\) others, so a sum of eight
would give eight edges on at most ten vertices. The next claim uses
the decomposition \(8=3+5\) by finding both witness sizes within a
single group.

\begin{claim}\label{clm:marks}
Suppose \(G_S\) contains \(k\ge2\) diamonds. For each of them, write
\(S=xyz\) and \(D=\{xuv,yuv\}\), and mark the pairs \(zu,zv\).
The \(2k\) marked pairs are distinct members of \(B\), and each has
both a three-edge and a five-edge witness in \(G_S\). Two distinct
groups with at least two diamonds each have disjoint sets of marked pairs.
\end{claim}

\begin{claimproof}
Both \(u,v\) lie outside \(S\), since \(S\) is a singleton component.
The exterior vertices of different diamonds in \(G_S\) are distinct.
Otherwise the four edges of two diamonds together with \(S\) would
span at most six vertices, contrary to sparsity for five edges. The
exterior endpoint of any marked pair therefore identifies its diamond,
and the two marks from that diamond are distinct.

For \(p=zu\) or \(zv\), the triples \(xyz,xuv,yuv\) give a three-edge
witness on five vertices. None covers \(p\). Any further triple of
\(H\) covering \(p\) would give four edges on at most six vertices,
so \(p\in B\). A second diamond has its tips in \(S\) and introduces
two new exterior vertices. Adding its edges gives a five-edge witness
for \(p\) on seven vertices.

Suppose that two distinct groups, each containing at least two
diamonds, mark the same pair \(p\). Take a three-edge witness for
\(p\) from the first group and a five-edge witness from the second.
They are edge-disjoint, yet their eight edges would span at most
\(5+7-2=10\) vertices because both supports contain \(p\). This is
the \(3+5\) case of the \hyperlink{common-pair-sumset}{sumset observation}.
\end{claimproof}

The restriction to groups with at least two diamonds matters. The
one-diamond groups \(\{034,123,124\}\) and \(\{067,156,157\}\) both mark
\(01\) under the same rule. Their vertex sets meet only in \(0,1\), and
each triple meets \(\{0,1\}\) in at most one vertex. Four edges split
\(3+1\) span at least \(5+3-1=7\) vertices. In a \(2+2\) split the
bound is \(5+4-2=7\) if one side is not a diamond. The two diamonds
themselves meet only at \(1\) and also span seven vertices. Five and
six edges span at least \(5+4-2=7\) and \(5+5-2=8\) vertices,
respectively. Any two distinct triples span at least four vertices.
Three from one group span five, and three split between groups span
at least \(4+3-1=6\). Thus the two groups can occur together in \(H\).

A one-diamond group already contributes weight \(6\cdot8=16\cdot3\)
through the eight pairs in its two-shadow. We therefore count marked
pairs only for groups with at least two diamonds when adding the
weights of the parts.

\begin{claim}\label{clm:total}
For every admissible \((6,4)\)-free triple system \(H\),
\(\sum_{p\in\pairs{V(H)}}w_H(p)\ge16e(H)\).
\end{claim}

\begin{claimproof}
In a three-edge component choose adjacent triples \(h_1,h_2\), then
the third triple \(h_3\), adjacent to some \(h_a\) with \(a\in\{1,2\}\).
The three triples span at most five vertices by connectedness and at
least five by sparsity. Thus \(h_3\) adds one vertex along a pair
already covered by \(h_a\). The two-shadow
has \(3+2+2=7\) pairs. Write \(p_1=h_1\mathbin{\triangle}h_2\) and
\(p_2=h_3\mathbin{\triangle}h_a\). Neither \(h_1\) nor \(h_2\) covers
\(p_1\). Since the old pair of \(h_3\) lies in \(h_a\), \(h_3\)
cannot cover \(p_1\) either. The pair \(p_2\) joins the new vertex to
the vertex of \(h_a\) omitted by \(h_3\). Thus \(p_1,p_2\) are distinct,
each has a two-edge witness, and neither is covered within the component.
Any outside triple covering either pair would give four edges on at most
six vertices. Hence \(p_1,p_2\in A\).

A diamond whose tip pair lies outside \(P_1(H)\) contributes five
shadow pairs and one pair in \(A\). All pairs counted in \(A\) from
different components are distinct, since two edge-disjoint two-edge
witnesses for one pair would give four edges on at most six vertices.
If \(G_S\) contains \(k\) diamonds, its \(1+2k\) edges cover exactly
\(3+5k\) pairs, by disjointness of the component two-shadows. For
\(k\ge2\), Claim~\ref{clm:marks} supplies \(2k\) additional contributions
from \(B\). Counting the three summands of \(w\) gives the following
bounds for each part of the edge partition.

\begin{center}
\small
\renewcommand{\arraystretch}{1.13}
\begin{tabular}{@{}lccc@{}}
\toprule
Edge group & Edges \(m\) & Weight counted & \(16m\)\\
\midrule
Three-edge component & \(3\) & \(6\cdot7+3\cdot2=48\) & \(48\)\\
Diamond with tip pair in \(A\) & \(2\) & \(6\cdot5+3=33\) & \(32\)\\
\(G_S,\ k=0\) & \(1\) & \(18\) & \(16\)\\
\(G_S,\ k=1\) & \(3\) & \(48\) & \(48\)\\
\(G_S,\ k=2,3\) & \(1+2k\) & \(6(3+5k)+2k=18+32k\) & \(16+32k\)\\
\bottomrule
\end{tabular}
\end{center}

Each shadow pair is counted once. The contributions from \(A\) are
distinct across components, and the contributions from \(B\) are
distinct across the groups that use marks. A pair counted once in each
of \(A,B\) has weight \(3+1\). Each part with \(m\) edges accounts for
weight at least \(16m\), so the total weight is at least \(16e(H)\).
\end{claimproof}

Claim~\ref{clm:total} accounts for the edges of \(H\). Each removed
configuration \(Q_i\) witnesses all fifteen pairs on \(X_i\). To
determine the gain from restoring \(Q_i\), we must bound the weight
that \(H\) has already assigned to these pairs.

\begin{claim}\label{clm:six}
Let \(Q\) be a \((6,4)\)-configuration in an admissible \(F\), and put \(X=V(Q)\).
For any subhypergraph \(K\subseteq F\) with \(E(K)\cap Q=\varnothing\),
\(\sum_{p\in\pairs{X}}w_K(p)\le18\).
The constant \(18\) is sharp.
\end{claim}

\begin{claimproof}
For \(J\subseteq E(K)\), we have \(|Q\cup J|=4+|J|\) and
\(|V(Q\cup J)|=6+u_X(J)\). Applying the sparsity conditions to \(Q\cup J\)
gives
\[
 u_X(J)\ge
 \begin{cases}
   |J|,&1\le |J|\le3,\\
   5,&|J|=4.
 \end{cases}
\]
Let \(b\) be the number of edges of \(K\) meeting \(X\) in exactly two
vertices. The bound for one edge shows that no edge of \(K\) lies in
\(X\). The bound for four edges gives \(b\le3\), since four edges of
this type would use at most four exterior vertices. In particular,
\(|P_1(K)\cap\pairs{X}|\le b\).

Suppose \(p\in\pairs{X}\setminus P_1(K)\) has a \(j\)-edge witness
\(J\), where \(j=2\) or \(3\). Then \(|V(J)|=j+2\) and \(p\subseteq V(J)\).
Since at least \(j\) vertices of \(J\) are exterior, we have
\[
   V(J)\cap X=p,\qquad u_X(J)=j.
\]
None of the \(b\) edges belongs to \(J\), since such an edge of \(J\)
would cover \(p\). If \(b\ge4-j\), adjoining \(4-j\) of them would give
four edges with at most \(j+(4-j)=4\) exterior vertices. Consequently
\[
  B(K)\cap\pairs{X}=\varnothing\quad\text{if }b\ge1,\qquad
  A(K)\cap\pairs{X}=\varnothing\quad\text{if }b\ge2.
\]

There is at most one pair in \(A(K)\cap\pairs{X}\). A two-edge witness
for such a pair \(xy\) uses exactly two exterior vertices \(u,v\), and
each edge contains at most one of \(x,y\). Its edges must therefore be
\(xuv,yuv\). Suppose two different pairs had such witnesses. If they
were edge-disjoint, their four edges would use at most four exterior
vertices. If they shared one edge, this would fix the same exterior
pair \(uv\) for both witnesses, giving three distinct edges with only
two exterior vertices. Both cases violate the bound on \(u_X\).
Identical witnesses give the same pair \(V(J)\cap X\).

If \(b=0\), at most one pair in \(A(K)\) and at most fifteen in \(B(K)\)
contribute weight inside \(X\), giving at most \(3+15=18\). If \(b=1\),
there is no contribution from \(B(K)\), so the weight is at most
\(6+3=9\). For \(2\le b\le3\), only shadow pairs contribute, giving
weight at most \(6b\le18\).

For equality, take \(X=\{1,\ldots,6\}\), \(Q=\{123,124,125,126\}\),
and let \(K\) consist of \(127,138,149\) and a triple on three fresh
vertices. Put \(E(F)=Q\cup E(K)\). Every nonempty subset of \(Q\)
spans two more vertices than edges, and each added edge of \(K\)
supplies its own exterior vertex. The first three edges of \(K\) meet
pairwise only at \(1\), and the last is disjoint from them, so the
sparsity conditions also hold for subsets of \(E(K)\) alone. All eight
edges span twelve vertices. Here \(b=3\), and the shadow pairs in \(X\)
are exactly \(12,13,14\). Their total weight is \(18\).
\end{claimproof}

To add the gains from Claim~\ref{clm:six}, we first check that
different \(Q_i\) contribute disjoint sets of pairs. If \(i\ne j\)
and \(|X_i\cap X_j|\ge2\), the eight distinct edges in \(Q_i\cup Q_j\)
span at most \(6+6-2=10\) vertices. Thus the sets \(\pairs{X_i}\) are
pairwise disjoint. Each consists of fifteen pairs in \(P_4(F)\), all
with witness \(Q_i\).

Raise the weight of every pair in \(\bigcup_{i=1}^{q}\pairs{X_i}\) to
six. Every pair of positive weight belongs to \(P_{\le4}(F)\), and
no weight exceeds six. Claim~\ref{clm:six} applies with \(K=H\) and
\(Q=Q_i\) for each \(i\), since \(E(H)\cap Q_i=\varnothing\).
Together with Claim~\ref{clm:total}, this gives
\begin{align*}
  6|P_{\le4}(F)|
  &\ge \sum_{p\in\pairs{V(F)}}w(p)
      +\sum_{i=1}^{q}\left(6\binom{6}{2}-\sum_{p\in\pairs{X_i}}w(p)\right)\\
  &\ge 16e(H)+(90-18)q\\
  &=16\bigl(e(F)-4q\bigr)+72q
   =16e(F)+8q .
\end{align*}
Dividing by two proves the finite pair inequality.
\end{proof}

\begin{proof}[Proof of Theorem~\ref{thm:density}]
Let \(F\) be an \(n\)-vertex triple system satisfying the sparsity
conditions, and choose a maximal family as in Theorem~\ref{thm:finite}.
Since \(q\ge0\) and \(P_{\le4}(F)\subseteq\pairs{V(F)}\), the finite
inequality gives
\[
  e(F)\le\frac38|P_{\le4}(F)|
       \le\frac38\binom n2=\frac{3}{16}n(n-1).
\]
Maximising over \(F\) gives \(g(n)/n^2\le(3/16)(1-1/n)\).
The \hyperlink{dp-reduction}{reduction of Delcourt and Postle} with
\(k=8\) now gives
\[
  \limsup_{n\to\infty}\frac{B_3(n,10,8)}{n^2}
  =\limsup_{n\to\infty}\frac{g(n)}{n^2}\le\frac{3}{16}.
\]
Their \hyperlink{dp-limit}{limit theorem} identifies the left-hand
side with \(\pi_8\). Equality follows from the
\hyperlink{ps-lower}{lower bound of Pikhurko and Sun}.
\end{proof}

\begin{corollary}\label{cor:colour}
At the linear threshold for \(K_{10}\), the minimum number of colours satisfies
\[
  \liminf_{n\to\infty}\frac{f(n,10,38)}{n}\ge\frac{13}{16}.
\]
\end{corollary}

\begin{proof}
Since \(q_{\mathrm{lin}}(10)=\binom{10}{2}-10+3=38\), the bound of
Bennett, Cushman and Dudek~\cite[Theorem~6 in the published version]{BCD}
at \(p=10\) gives \(\liminf_{n\to\infty} f(n,10,38)/n\ge1-\pi_8\).
By Theorem~\ref{thm:density}, \(1-\pi_8=1-3/16=13/16\).
\end{proof}

\subsection*{Funding and conflicts of interest}
The authors received no funding for this research and declare no
conflicts of interest.


\end{document}